\documentclass[11pt]{article}
\usepackage[T1]{fontenc}
\usepackage{lmodern}
\usepackage[letterpaper,margin=1in]{geometry}
\usepackage{amsmath,amssymb,amsthm,mathtools}
\usepackage{graphicx,booktabs,array,tikz,microtype,needspace}
\usepackage[hidelinks,hyperfootnotes=false]{hyperref}
\newtheorem{theorem}{Theorem}[section]
\newtheorem{lemma}[theorem]{Lemma}
\newtheorem{proposition}[theorem]{Proposition}
\theoremstyle{definition}
\newtheorem{definition}[theorem]{Definition}
\newcommand{\Hh}{\mathcal H}
\newcommand{\F}{\mathcal F}
\newcommand{\M}{\mathcal M}
\newcommand{\ex}{\operatorname{ex}_{\circ}}
\numberwithin{equation}{section}
\hypersetup{pdfauthor={Qiaoling Lin},pdftitle={The odd-order convex geometric S3 extremal problem},pdfkeywords={convex geometric hypergraph, extremal triangle family, cyclic order}}
\begin{document}
\null\vspace{-9bp}
{\centering
{\LARGE\bfseries The odd-order convex geometric $S_3$ extremal problem\par}
\vspace{12bp}
{\large Qiaoling Lin\textsuperscript{*}\par}
\vspace{6bp}
{\small School of Mathematics and Statistics, Fuzhou University\\
Fuzhou, Fujian, China\par}
}
\vspace{13bp}
\begin{center}
\begin{minipage}{415bp}
\small
{\centering\textbf{Abstract}\par}
\vspace{7bp}
\setlength{\parindent}{15bp}
\indent
Two triangles in a strictly convex polygon form $S_3$ if they share exactly one vertex and the sides opposite
that vertex cross properly. For every odd $n\ge5$, we prove that the maximum size of an $S_3$-free family of
triangles on the vertices of a strictly convex $n$-gon is $(n-1)(n-2)/2+1$ and determine all extremal families
up to dihedral relabeling of the vertices. This answers a question of F\"uredi, Mubayi, O'Neill, and
Verstra\"ete. The proof combines noncrossing vertex links, cyclic integer cuts, and an exact count of the
pages excluded from boundary-edge books.
\end{minipage}
\end{center}

\section{Introduction}
Extremal geometric problems ask how large a family of segments or polygons can be while avoiding a prescribed
intersection pattern. In the convex setting, an early exact result is the theorem of Capoyleas and
Pach~\cite{CapoyleasPach1992} on chords with no large pairwise crossing subfamily. For triangles, both the
common vertices and the cyclic order of the other vertices matter.

The triangle-pair problem has a direct precursor in the work of Bra\ss, Rote, and
Swanepoel~\cite{BrassRoteSwanepoel2001} on triangles of maximum area or perimeter. Bra\ss~\cite{Brass2004}
subsequently studied forbidden pairs systematically. Up to cyclic order and reflection there are eight pair
configurations: two sharing an edge, three sharing one vertex, and three with disjoint vertex sets. Aronov,
Dujmovi\'c, Morin, Ooms, and Xavier da Silveira~\cite{AronovEtAl2019} considered all $256$ forbidden subsets,
obtaining bounds within a logarithmic factor in $248$ cases and relating the remaining eight to tripod
packing. Related developments include ordered and convex geometric hypergraph problems~\cite{FJKMV2021} and
saturation questions for triangle pairs~\cite{ONeillSpiro2023}.

\begin{figure}[t]
\centering
\begin{tikzpicture}[scale=1]
\foreach \j/\lab in {0/v,1/a,2/b,3/c,4/d}{
 \coordinate (p\j) at (90-72*\j:1.25);
 \fill (p\j) circle (1.4pt);
 \node at (90-72*\j:1.49) {$\lab$};
}
\draw[gray!55] (p0)--(p1)--(p2)--(p3)--(p4)--cycle;
\draw[thick] (p0)--(p1)--(p3)--cycle;
\draw[thick,dashed] (p0)--(p2)--(p4)--cycle;
\end{tikzpicture}
\setlength{\abovecaptionskip}{3bp}
\caption{The configuration $S_3$: triangles $vac$ and $vbd$ have $v$ as their only common vertex, and $ac$ crosses $bd$.}
\label{fig:S3}\vspace{-7bp}
\end{figure}
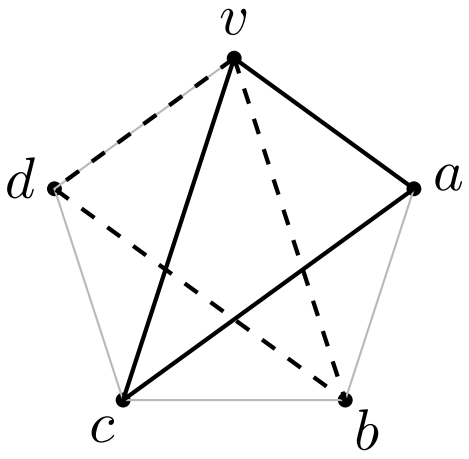

Let $V=\{v_0,\ldots,v_{n-1}\}$ be the vertex set of a strictly convex polygon, listed in clockwise order. A
\emph{convex geometric $3$-uniform hypergraph} is a family $\Hh\subseteq\tbinom V3$, whose triples we regard
as triangles. Two triangles form $S_3$ if they share exactly one vertex and the sides opposite that vertex
cross in their relative interiors (Figure~\ref{fig:S3}). A family is \emph{$S_3$-free} if it contains no such
pair. Write
\[
 \ex(n,S_3)=\max\bigl\{|\Hh|:\Hh\subseteq\tbinom V3\text{ is }S_3\text{-free}\bigr\}.
\]
Strict convexity makes this number depend only on the cyclic order.

F\"uredi, Mubayi, O'Neill, and Verstra\"ete~\cite{FMOV2022} proved that $\ex(n,S_3)=n(n-2)/2$ for even
$n\ge4$. For odd $n\ge5$, they constructed a family of size $(n-1)(n-2)/2+1$ and asked whether it is optimal
and which families attain this size~\cite[Problem~1.3]{FMOV2022}. We answer both questions.

\begin{theorem}\label{thm:value}
For every odd $n\ge5$,
\[
 \ex(n,S_3)=\frac{(n-1)(n-2)}2+1.
\]
\end{theorem}

\begingroup
\renewcommand{\thefootnote}{*}
\setlength{\skip\footins}{1pt}
\enlargethispage{10pt}
\footnotetext{E-mail address: \href{mailto:linqiaoling1227@163.com}{\texttt{linqiaoling1227@163.com}}.\par\vspace{18bp}}
\newpage
\endgroup

\begingroup
\addtolength{\abovedisplayskip}{-4bp}
\addtolength{\belowdisplayskip}{-4bp}
\addtolength{\abovedisplayshortskip}{-3bp}
\addtolength{\belowdisplayshortskip}{-4bp}
To describe equality, put
\begin{equation}\label{eq:parameters}
 n=2m+1\ge5,\qquad N=n-4,\qquad e_i=\{v_i,v_{i+1}\}.
\end{equation}
Subscripts are read modulo $n$. Intervals $[a,b]$ are ordinary integer intervals, empty when $a>b$. A triangle
has \emph{type $j$} if it contains $j$ polygon boundary edges. The possible types are $0,1,2$; the type-$2$
triangles are the \emph{ears} $\{v_i,v_{i+1},v_{i+2}\}$, and a type-$0$ triangle has pairwise nonconsecutive
vertices.

The \emph{boundary book} over $e_i$ consists of the triangles containing $e_i$. Its $N$ non-ear pages are
\[
 T_i(q)=\{v_i,v_{i+1},v_q\},\qquad q\notin\{i-1,i,i+1,i+2\}\pmod n.
\]
Every type-$1$ triangle belongs to a unique book. For a family $\Hh$, let $U_i$ be the set of remote
labels $q$ for which the non-ear page $T_i(q)$ belongs to $\Hh$, let $u_i=|U_i|$, and let $\F$ be the
type-$0$ subfamily. The book over $e_i$ is called empty if $U_i=\varnothing$. Set
\[
 \M=\{e_3,e_5,\ldots,e_{n-2}\},\qquad E_k=\{v_0,v_2,v_k\}.
\]
The edges of $\M$ form a matching covering $v_3,\ldots,v_{n-1}$.
Each family below contains all ears and all non-ear pages of the books in $\M$, subject to the deletions
specified below. Outside $\M$, non-ear pages may occur only in the $e_0$-book and $e_1$-book; the type-$0$
triangles are exactly those specified.

\vspace{-3bp}
\begin{definition}\label{def:forms}
The three forms are:
\begin{enumerate}
\setlength{\itemsep}{0pt}
\item[(A)] \emph{Threshold split.} For $t\in\mathbb{Z}$ with $3\le t\le n-1$, take
\[
 U_0=[t,n-2],\qquad U_1=[4,t],\qquad \F=\varnothing.
\]
\item[(B)] \emph{Single exchange.} For $4\le k\le n-2$, start with form~A at $t=k$, add $E_k$, and delete the
page with remote vertex $v_1$ from the unique book in $\M$ whose boundary edge contains $v_k$.
\item[(C)] \emph{Double exchange.} For odd $k$ with $5\le k\le n-4$, take
\[
 U_0=[k+1,n-2],\qquad U_1=[4,k],\qquad \F=\{E_k,E_{k+1}\},
\]
and delete the page with remote vertex $v_1$ from the $e_k$-book.
\end{enumerate}\vspace{-3bp}
An empty parameter range gives no family of that form. Only form~A occurs for $n=5$, and only forms~A and~B
occur for $n=7$. The odd-order example in~\cite[Construction~6]{FMOV2022} is form~A with $t=n-1$.
\end{definition}

\vspace{-5bp}
\noindent\textbf{Dihedral maps.}
For a fixed $s\in\{0,\ldots,n-1\}$, the rotation $v_i\mapsto v_{i+s}$ shifts every vertex by $s$ steps
clockwise, and the reflection $v_i\mapsto v_{s-i}$ sends $v_0$ to $v_s$ and reverses the cyclic order. All
subscripts are taken modulo $n$. Each map $\phi$ acts on a triangle by sending $\{v_i,v_j,v_k\}$ to
$\{\phi(v_i),\phi(v_j),\phi(v_k)\}$, and the dihedral image of a family is obtained by applying the same
$\phi$ to every triangle. Since the maps preserve cyclic order up to reversal, they preserve boundary edges
and alternation of chord endpoints, and hence preserve triangle types and $S_3$-freeness.

\vspace{-5bp}
\begin{theorem}\label{thm:classification}
For every odd $n\ge5$, an $S_3$-free family on $n$ vertices is extremal if and only if it is a dihedral image
of a family in Definition~\ref{def:forms}, under $i\mapsto i+s$ or $i\mapsto s-i$ modulo $n$. The three forms
contain zero, one, and two type-$0$ triangles, respectively, and hence are disjoint up to these relabelings.
Parameters within a form need not be unique up to dihedral equivalence.
\end{theorem}
\endgroup

The proof compares type-$0$ triangles with missing book pages. Noncrossing links give local capacity bounds,
while cyclic cuts control the page count through their descending runs. Equality then forces exact completion
of the compatible books and leaves four possible incidence patterns when there are $m$ descending runs and the
unique run of length two is descending. Sections~\ref{sec:local}--\ref{sec:upper} prove the upper bound,
Sections~\ref{sec:equality-defect}--\ref{sec:equality-classification} classify equality with the maximum
number of runs, and Section~\ref{sec:remaining} excludes the remaining pattern.
Section~\ref{sec:constructions} verifies the constructions.

\section{Noncrossing links and cyclic cuts}\label{sec:local}
Fix an $S_3$-free family $\Hh$.
Write $x_+=\max\{x,0\}$ and $d_{\mathcal A}(v)=|\{T\in\mathcal A:v\in T\}|$. For the type-$0$ subfamily $\F$, put
\[
 p=\sum_i u_i,\qquad z=|\F|,\qquad z_i=d_{\F}(v_i).
\]

\begin{lemma}\label{lem:crossing}
Two chords with four distinct endpoints cross properly if and only if their endpoints alternate around the polygon.
\end{lemma}
\begin{proof}
The four endpoints form a convex quadrilateral. The chords cross precisely when they are its diagonals, which is equivalent to alternation.
\end{proof}

\begin{lemma}\label{lem:ears}
No ear forms $S_3$ with another triangle. Pages of books whose boundary edges are pairwise nonadjacent are mutually compatible.
\end{lemma}
\begin{proof}
In the ear $\{v_i,v_{i+1},v_{i+2}\}$, the side opposite either outer vertex is a boundary edge and cannot
cross a chord properly. The side opposite the middle vertex is $v_iv_{i+2}$. One of the two open boundary arcs
between $v_i$ and $v_{i+2}$ contains exactly one polygon vertex, namely $v_{i+1}$. So any crossing chord must
use $v_{i+1}$. It cannot therefore be the opposite side of another triangle at that vertex.

For pages from nonadjacent books, a unique common vertex is remote in at least one page: otherwise the two
boundary edges would share an endpoint. That page has a boundary edge as its opposite side, preventing a
crossing. Pairs sharing zero or two vertices do not form $S_3$.
\end{proof}

We henceforth include all ears: adding them preserves $S_3$-freeness, and every extremal family contains them. There are $n$ ears, so
\begin{equation}\label{eq:count}
 |\Hh|=n+p+z,\qquad \sum_i z_i=3z.
\end{equation}

\begin{lemma}\label{lem:local}
For every $i$,
\begin{equation}\label{eq:local}
 u_{i-1}+u_i+z_i\le N.
\end{equation}
Consequently,
\begin{equation}\label{eq:global}
 2p+3z\le nN.
\end{equation}
\end{lemma}
\begin{proof}
Following the noncrossing-link argument of F\"uredi et al.~\cite[Lemma~8.1]{FMOV2022}, consider the link graph
at $v_i$: its vertices are $V\setminus\{v_i\}$ and its edges are the pairs $v_av_b$ with
$\{v_i,v_a,v_b\}\in\Hh$. Crossing link edges would give $S_3$ at $v_i$, so none occur.

Delete link edges that are polygon boundary edges, restore $v_i$ as an isolated vertex, and add the boundary
cycle. Extend the resulting noncrossing graph to a triangulation: any bounded face with at least four vertices
is convex and admits another diagonal. If this extension has $D$ diagonals and $f$ bounded faces, Euler's
formula~\cite[Theorem~4.2.9]{Diestel2017} and counting triangle sides give $f=D+1$ and $3f=n+2D$. Thus
$D=n-3$, bounding the original number of diagonals.

The retained link edges include the centered ear's diagonal $v_{i-1}v_{i+1}$, the $u_{i-1}+u_i$ edges from
incident non-ear books, and the $z_i$ edges from type-$0$ triangles. These are distinct diagonals, since each
non-ear page has a unique boundary edge and type-$0$ triangles have none. Hence
\[
 1+u_{i-1}+u_i+z_i\le n-3=N+1.
\]
This proves~\eqref{eq:local}. Summing counts each page twice, once at each endpoint of its unique boundary
edge, and each type-$0$ triangle three times. This gives~\eqref{eq:global}.
\end{proof}

At $v_i$, use the integer lift $i+1<\cdots<i+n-1$ of the other cyclic labels. The remote labels for books
$e_i$ and $e_{i-1}$ then lie in $[i+3,i+n-2]$ and $[i+2,i+n-3]$, respectively. Remote labels are interpreted
in the current lift; increasing $i$ by $n$ translates all labels by $n$.

\begin{lemma}\label{lem:adjacent}
For $x\in U_{i-1}$ and $y\in U_i$ in this lift, the pages form $S_3$ exactly when $x<y$. Thus compatibility requires $y\le x$.
\end{lemma}
\begin{proof}
For $x=y$ the pages share two vertices. Otherwise their unique common vertex is $v_i$, and their opposite
endpoint pairs $(i+1,y)$ and $(x,i+n-1)$ alternate precisely when
\[
 i+1<x<y<i+n-1.
\]
Apply Lemma~\ref{lem:crossing}.
\end{proof}

\begin{lemma}\label{lem:cuts}
There are integers $K_i=i+2+h_i$, with $0\le h_i\le N$ and $h_{i+n}=h_i$, such that
\[
 x\le K_i\quad(x\in U_i),\qquad K_i\le y\quad(y\in U_{i-1}).
\]
They satisfy
\begin{equation}\label{eq:cuts}
 u_i\le(h_i-h_{i+1})_+.
\end{equation}
If $h_i>h_{i+1}$ and equality holds in~\eqref{eq:cuts}, then $U_i=[K_{i+1},K_i]$ in the corresponding lift.
\end{lemma}
\begin{proof}
Set
\[
 L_i=\max(\{i+2\}\cup U_i),\qquad
 R_i=\min(\{i+n-2\}\cup U_{i-1}).
\]
Lemma~\ref{lem:adjacent} gives $L_i\le R_i$ when both books are nonempty. If both books are empty, the
auxiliary endpoints give $L_i=i+2\le R_i=i+n-2$. If $U_i=\varnothing$, then $L_i=i+2\le R_i$. If
$U_{i-1}=\varnothing$, then $L_i\le i+n-2=R_i$. Choose $K_i=L_i$. Then $K_i\in[i+2,i+n-2]$ and
$K_{i+n}=K_i+n$, giving the stated bounds and periodicity of $h_i$.

The cuts at both endpoints of $e_i$, expressed in a common lift, give $K_{i+1}\le x\le K_i$ for every $x\in
U_i$. No translation is needed: every remote label of the $e_i$-book lies in the lifts at both endpoints. This
interval contains
\[
 (K_i-K_{i+1}+1)_+=(h_i-h_{i+1})_+
\]
integer labels. These are valid non-ear labels because $K_{i+1}\ge i+3$ and $K_i\le i+n-2$.
Thus~\eqref{eq:cuts} holds, with equality at a positive value precisely when the interval is filled.
\end{proof}

A step $i$ is \emph{descending} if $h_i>h_{i+1}$. A \emph{descending run} is a maximal nonempty cyclic block
of descending steps; maximal blocks of the other steps are \emph{non-descending runs}. Run lengths count
steps, equivalently boundary edges.

\begin{lemma}\label{lem:runs}
If there are $r$ descending runs, then
\begin{equation}\label{eq:runs}
 r\le m,\qquad p\le\sum_i(h_i-h_{i+1})_+\le rN\le mN.
\end{equation}
\end{lemma}
\begin{proof}
If no step descends, cyclicity makes the heights constant and~\eqref{eq:cuts} gives $p=0$. Otherwise both
kinds of step occur. Their nonempty runs alternate, so $2r\le n=2m+1$ and $r\le m$. The drops along each
descending run telescope to the difference of its endpoint heights, at most $N$. Sum over the runs and
apply~\eqref{eq:cuts}.
\end{proof}

\section{The numerical upper bound}\label{sec:upper}
Define the \emph{page defect} $d=mN-p\ge0$. By~\eqref{eq:count} and
$\frac{(n-1)(n-2)}2+1=\frac{n^2-3n+4}{2}=n+mN$, the desired bound is equivalent to $z\le d$. Substituting
$p=mN-d$ into~\eqref{eq:global} gives
\begin{equation}\label{eq:defect-bound}
 3z\le N+2d.
\end{equation}
For $d\ge N$ this yields $z\le d$. Assume $d<N$. Then $p>(m-1)N$, so~\eqref{eq:runs} forces $r=m$. Whenever
$r=m$, the $2m$ runs occupy $2m+1$ steps, so exactly one run has length two, and all others have length one.

For a descending run $R$, put
\[
 c(R)=N-\sum_{e_i\in R}u_i\ge0.
\]
The cost is nonnegative because the pages along a run are bounded by its telescoping drop, at most $N$.
Non-descending books are empty by~\eqref{eq:cuts}; there are $m$ descending runs, so
\begin{equation}\label{eq:run-cost}
 \sum_R c(R)=d.
\end{equation}
For a one-step descending run $e_i$, write $c_i=N-u_i$. Its neighboring books are empty, and~\eqref{eq:local} gives
\begin{equation}\label{eq:endpoint-capacity}
 z_i\le c_i,\qquad z_{i+1}\le c_i.
\end{equation}
Thus endpoints of full one-step books have type-$0$ degree zero.

\subsection{When the double run is non-descending}
The descending edges form a matching of size $m$, leaving one vertex uncovered. Every type-$0$ triangle uses
at least two covered vertices, from distinct matching edges because its vertices are nonconsecutive.
By~\eqref{eq:endpoint-capacity}, these edges must be \emph{deficient}, meaning $c_i>0$. Counting incidences
gives
\[
 2z\le\sum_{e_i\text{ deficient}}(z_i+z_{i+1})
 \le2\sum_{e_i\text{ deficient}}c_i=2d.
\]
Thus $z\le d$.

\subsection{When the double run is descending}
Rotate the labels so that the double run consists of $e_0$ and $e_1$, and put
\[
 P=\{v_0,v_1,v_2\},\qquad
 \M=\{e_3,e_5,\ldots,e_{n-2}\},\qquad c_{01}=N-u_0-u_1.
\]
Here $c_{01}$ is the double run's cost; the other descending runs are the edges in $\M$.

A type-$0$ triangle containing two vertices of $P$ must be an \emph{exception} $E_k=\{v_0,v_2,v_k\}$, where
$4\le k\le n-2$. Let $a$ count these exceptions. Each has one vertex covered by $\M$, while every other
type-$0$ triangle has at least two. Counting these incidences and applying~\eqref{eq:run-cost} yields
\begin{equation}\label{eq:exceptions-incidence}
 2z-a\le2\sum_{e_i\in\M}c_i=2(d-c_{01}).
\end{equation}

\begin{lemma}\label{lem:exceptions}
The number of exceptions satisfies $a\le c_{01}+1$.
\end{lemma}
\begin{proof}
If $a=0$, the assertion follows from $c_{01}\ge0$. Otherwise let $\ell,s$ be the smallest and largest remote
labels among the exceptions. At $v_0$, the opposite sides of $E_k$ and $T_0(q)$ are $v_2v_k$ and $v_1v_q$,
which cross exactly when $3\le q<k$. At $v_2$, comparison with $T_1(q)$ gives a conflict exactly when $k<q\le
n-1$. Equal remote labels give two shared vertices and are permitted. Hence
\[
 U_0\subseteq[s,n-2],\qquad U_1\subseteq[4,\ell].
\]
Thus $u_0\le n-1-s$, $u_1\le\ell-3$, and
\[
 c_{01}\ge(n-4)-(n-1-s)-(\ell-3)=s-\ell.
\]
There are at most $s-\ell+1$ exception labels, proving the claim.
\end{proof}

Combining the lemma with~\eqref{eq:exceptions-incidence}, we obtain
\[
 2z\le2d-2c_{01}+a\le2d-c_{01}+1.
\]
For $c_{01}\ge1$ this gives $z\le d$. For $c_{01}=0$, integrality of $z,d$ turns $2z\le2d+1$ into the same conclusion. Therefore
\begin{equation}\label{eq:upper}
 |\Hh|=n+p+z\le n+mN
 =\frac{n^2-3n+4}{2}=\frac{(n-1)(n-2)}2+1.
\end{equation}

\section{Exact page defects in an extremal family}
\label{sec:equality-defect}

Equality in \eqref{eq:upper} means $z=d$; hence
\eqref{eq:defect-bound} gives $d\leq N$. Lemma~\ref{lem:runs}
forces $r=m$ if $d<N$, and $r\in\{m-1,m\}$ if $d=N$.
Indeed, in the latter case $p=(m-1)N\leq rN$.
We first assume $r=m$. The $2m$ alternating
nonempty runs occupy $2m+1$ steps, so exactly one run has length
two and all others have length one.

\subsection{A non-descending double run}

Rotate so that the descending edges are $e_1,e_3,\ldots,e_{n-2}$,
a matching leaving $v_0$ uncovered. Put $c_B=N-u_i$ for $B=e_i$.
\eqref{eq:endpoint-capacity} gives $z_i,z_{i+1}\leq c_B$, and therefore
\begin{equation}
 2z\leq\sum_B(z_i+z_{i+1})\leq2\sum_Bc_B=2d=2z.
 \label{eq:equality-matching-chain}
\end{equation}
The first inequality counts at least two covered vertices in each
type-$0$ triangle. Equality makes this count exactly two, leaving
$v_0$ as its third vertex. Equality in the endpoint bounds also
holds separately on every matching edge. Thus every triangle of
$\F$ contains $v_0$ and, on every matching edge $B=\{x,x'\}$,
\begin{equation}
 d_{\F}(x)=d_{\F}(x')=c_B.
 \label{eq:equality-matching-saturation}
\end{equation}
Adjacency to $v_0$ gives $d_{\F}(v_1)=d_{\F}(v_{n-1})=0$, so
the first and last matching books are full.

If some book is deficient, let $B=e_s$ be the first deficient book in increasing label order. Among
triangles $\{v_0,v_x,v_y\}\in\F$ with $v_x\in B$, choose the
smallest partner label $y$, allowing either endpoint for $v_x$.
Such a triangle exists because its endpoint type-$0$ degrees equal the
positive cost $c_B$. Earlier matching blocks and the final
block have degree zero. As a type-$0$ triangle cannot use both
endpoints of $B$, we have $s+2\leq y\leq n-3$. If $v_w$ is the
other endpoint, every $B$-page with remote label $q>y$ is forbidden by the
crossing order $0<w<y<q$. These $n-1-y$ labels are valid non-ear
labels. Yet minimality of $y$ confines every partner of $v_x$ to
$[y,n-3]$, giving
\[
 d_{\F}(v_x)\leq n-2-y<n-1-y\leq c_B,
\]
contrary to \eqref{eq:equality-matching-saturation}. Thus $z=d=0$
and all matching books are full: the full books are $e_1,e_3,\ldots,e_{n-2}$ and this is a dihedral image of
form~A with $t=n-1$.

\subsection{Exact completion for a descending double run}

Rotate so that the double run is $e_0,e_1$, and write
\[
 P=\{v_0,v_1,v_2\},\qquad \M=\{e_3,e_5,\ldots,e_{n-2}\}.
\]
Only the two \emph{core books} $e_0,e_1$ and the \emph{external
books} in $\M$ can be nonempty. For $B\in\M$, let $D_B(\F)$
be the valid remote labels whose $B$-pages conflict with $\F$, and
put $\gamma_B=|D_B(\F)|$. Thus $\gamma_B$ counts forced
omissions, which may initially be fewer than actual omissions.

\begin{lemma}\label{lem:eq-external-capacity}
For $B=\{L,R\}\in\M$, one has
$d_{\F}(L),d_{\F}(R)\leq\gamma_B$.
\end{lemma}
\begin{proof}
Let $\Hh'$ be obtained from $\Hh$ by replacing the non-ear pages of the $B$-book with all $N-\gamma_B$ non-ear
pages of that book that are compatible with $\F$. These pages are mutually compatible because they all contain
the boundary edge $B$. Every other book with non-ear pages has a boundary edge disjoint from $B$, so its pages
are compatible with the replacement pages by Lemma~\ref{lem:ears}. The ears are also compatible with the
replacement pages by Lemma~\ref{lem:ears}. Hence $\Hh'$ is $S_3$-free.

At each endpoint of $B$, the other incident boundary book remains empty of non-ear pages. Since the type-$0$
subfamily of $\Hh'$ is still $\F$, applying~\eqref{eq:local} to $\Hh'$ at $L$ and $R$ gives
\[
 (N-\gamma_B)+d_{\F}(L)\le N,\qquad (N-\gamma_B)+d_{\F}(R)\le N.
\]
Thus $d_{\F}(L),d_{\F}(R)\le\gamma_B$.
\end{proof}

Let $W_0=[3,n-2]$ and $W_1=[4,n-1]$. For $j=0,1$, let $A_j(\F)$ be the labels in $W_j$ whose $e_j$-pages are
compatible with $\F$. By Lemma~\ref{lem:adjacent} with $i=1$, the core pages $T_0(x)$ and $T_1(y)$ form $S_3$
exactly when $x<y$.

A maximum compatible core is a largest mutually compatible collection of core pages each compatible with $\F$. Let $\alpha(\F)$ denote its size.

\begin{lemma}\label{lem:eq-core-optimum}
One has
\begin{equation}
 \alpha(\F)=\max_{3\leq t\leq n-1}
 \bigl(|A_0(\F)\cap[t,n-2]|+|A_1(\F)\cap[4,t]|\bigr).
 \label{eq:equality-core-optimum}
\end{equation}
\end{lemma}
\begin{proof}
Suppose $X \subseteq A_0(\F)$ and $Y \subseteq A_1(\F)$ give mutually compatible pages and both sets are
nonempty. Then $\min X \ge \max Y$. Taking $t = \max Y$ gives $X \subseteq [t, n - 2]$ and $Y \subseteq [4,
t]$. Enlarging these sets to the corresponding intersections in \eqref{eq:equality-core-optimum} cannot
decrease their total size. Conversely, for each $t$, those intersections contain no pair $x < y$, so their
pages are mutually compatible. If $Y = \emptyset$, use $t = 3$; if $X = \emptyset$, use $t = n - 1$.
\end{proof}

Define
\begin{equation}
 \gamma_*=N-\alpha(\F),\qquad
 C(\F)=\gamma_*+\sum_{B\in\M}\gamma_B.
 \label{eq:equality-exact-defect}
\end{equation}
$\gamma_*$ is the minimum core page deficit. Each ambient threshold split has $N$ pages, including $t=3,n-1$,
so $\gamma_*\ge0$. All compatible external pages can be taken together with a maximum compatible core by
Lemma~\ref{lem:ears}. Hence the maximum number of non-ear pages in these books with $\F$ fixed is $mN-C(\F)$.
If $p$ were smaller, replacing the non-ear pages by a collection attaining this maximum would produce a larger
$S_3$-free family with the same ears and the same type-$0$ subfamily $\F$. Thus extremality gives
$p=mN-C(\F)$. Since $d=z$, we obtain~\eqref{eq:equality-exact-completion}.

\begin{equation}
 p=mN-z=mN-C(\F),\qquad C(\F)=z.
 \label{eq:equality-exact-completion}
\end{equation}
Every compatible external page is consequently present, and the
actual core is maximum.

Partition $\F$ into exceptions, regular triangles and $P$-free triangles. An \emph{exception} contains two vertices of $P$ and hence is
$E_k=\{v_0,v_2,v_k\}$, $4\leq k\leq n-2$. A \emph{regular}
triangle contains exactly one vertex of $P$, its \emph{root}; a
\emph{$P$-free} triangle contains none. Let $a,b$ count exceptions
and $P$-free triangles. External endpoint incidences give
\begin{equation}
 2z-a+b=\sum_{B=\{L,R\}\in\M}
 \bigl(d_{\F}(L)+d_{\F}(R)\bigr)
 \leq2\sum_{B\in\M}\gamma_B=2(C(\F)-\gamma_*).
 \label{eq:equality-incidence}
\end{equation}
Indeed, an exception contributes one external incidence, a regular
triangle two, and a $P$-free triangle three. Their total is
$a+2(z-a-b)+3b=2z-a+b$.

If $a>0$, let $\ell$ and $s$ be the smallest and largest exception labels. The crossing argument in the proof
of Lemma~\ref{lem:exceptions} gives $A_0(\F)\subseteq[s,n-2]$ and $A_1(\F)\subseteq[4,\ell]$. Hence
$\alpha(\F)\le N-(s-\ell)$, so $\gamma_*\ge s-\ell\ge a-1$. Thus $a\le\gamma_*+1$, which also holds when
$a=0$.

Define the nonnegative endpoint slack
$s_B=2\gamma_B-d_{\F}(L)-d_{\F}(R)$. By
\eqref{eq:equality-exact-completion} and the incidence count in
\eqref{eq:equality-incidence},
\begin{equation}
 \sum_{B\in\M}s_B=a-b-2\gamma_*.
 \label{eq:equality-slack}
\end{equation}
Thus $2\gamma_*+b\leq a\leq\gamma_*+1$, leaving exactly
\begin{center}
\begin{tabular}{cccc}
\toprule
Model & $\gamma_*$ & $(a,b)$ & $\sum_{B\in\M}s_B$\\
\midrule
I & $0$ & $(0,0)$ & $0$\\
II & $0$ & $(1,0)$ & $1$\\
III & $0$ & $(1,1)$ & $0$\\
IV & $1$ & $(2,0)$ & $0$\\
\bottomrule
\end{tabular}
\end{center}
For clarity, $\gamma_*\geq2$ is impossible; $\gamma_*=1$ forces
$a=2,b=0$; and $\gamma_*=0$ permits $a\in\{0,1\}$ with
$0\leq b\leq a$.

\section{Saturated endpoints and rigidity of the core}
\label{sec:equality-rigidity}

An endpoint of $B$ is \emph{saturated} if its type-$0$ degree is $\gamma_B$. An endpoint of $B$ is \emph{positive} if its type-$0$ degree is positive.

\begin{lemma}\label{lem:eq-root-zero}\label{lem:eq-root-two}
Let $v_x$ be a positive saturated endpoint of $B=e_s\in\M$.
If every triangle of $\F$ containing $v_x$ has the form
$\{v_0,v_x,v_y\}$ with $y\ne2$, the partner-label set of $v_x$ is
$[n-\gamma_B-1,n-2]$. In particular, $n-2$ is a partner label.
If instead they all have the form $\{v_2,v_x,v_y\}$ with $y\ne0$, it is
$[4,\gamma_B+3]$.
In particular, $4$ is a partner label.
\end{lemma}
\begin{proof}
Consider root $v_0$, and let $v_w$ be the other endpoint of $B$.
A left partner $y<s$ forbids every remote label in $[1,y-1]$,
by the crossing order $0<q<y<w$. A right partner $y>s+1$
forbids $[y+1,n-1]$, by $0<w<y<q$. The two forbidden intervals are disjoint whenever both occur. The non-ear
labels of the $B$-book exclude $s-1,s,s+1,s+2$ modulo $n$, so all counted labels are valid non-ear labels and
every such forced label belongs to $D_B(\F)$.

Let $Y$ be the partner set, so $|Y|=\gamma_B$. Partners $1,2,n-1$
are excluded. If left partners exist with largest label $\ell$,
there are at most $\ell-2$ of them, but they forbid $\ell-1$
prefix pages. If right partners also exist with smallest label $r$,
there are at most $n-1-r$ of them, and they forbid a disjoint
suffix of that size. Thus left partners would force more than
$|Y|$ forbidden pages, a contradiction. All partners lie to the
right. For $r=\min Y$,
\[
 Y\subseteq[r,n-2],\qquad [r+1,n-1]\subseteq D_B(\F),\qquad
 |Y|\leq n-1-r\leq\gamma_B=|Y|.
\]
The two bounding intervals have the same size; equality makes
$Y$ fill its interval and gives $r=n-\gamma_B-1$. The reflection
$j\mapsto2-j\pmod n$ preserves $\M$ and forbidden-page counts,
exchanges roots $v_0,v_2$, and sends this interval to
$[4,\gamma_B+3]$, proving the second assertion.
\end{proof}

\begin{lemma}\label{lem:eq-core-rigidity}
In the current extremal family, if $\gamma_*=0$, the actual core is
\begin{equation}
 U_0=[t,n-2],\qquad U_1=[4,t],\qquad3\leq t\leq n-1.
 \label{eq:equality-full-core}
\end{equation}
An exception $E_k$ forces $t=k$. Regular triangles with external
labels $x<y$ satisfy $y\leq t$ at root $v_0$ and $x\geq t$ at
root $v_2$; none has root $v_1$.

If $\gamma_*=1$ and $a=2$, the exceptions are $E_k,E_{k+1}$ and
\begin{equation}
 U_0=[k+1,n-2],\qquad U_1=[4,k].
 \label{eq:equality-defective-core}
\end{equation}
The corresponding restrictions are $y\leq k+1$ at root $v_0$,
$x\geq k$ at root $v_2$, and no root $v_1$.
\end{lemma}
\begin{proof}
For $\gamma_*=0$, the maximum core fits a threshold by
Lemma~\ref{lem:eq-core-optimum}. Its $N$ pages fill the ambient
split completely. An exception $E_k$ forbids every label below $k$ in the $e_0$-book and every label above $k$
in the $e_1$-book. The complete split therefore forces $t\ge k$ and $t\le k$. Hence $t=k$.

At root $v_0$, the conflict with $T_0(q)$ occurs exactly when
$x<q<y$. If $y>t$, choose $q=\max\{t,x+1\}\in[t,n-2]$; since
$3\leq x<y\leq n-2$ and $y-x\geq2$, this is a present
conflicting page. Similarly, at root $v_2$, if $x<t$ choose
$q=\min\{t,y-1\}\in[4,t]$. These choices include the endpoint
thresholds. At root $v_1$, any integer $q\in(x,y)$ belongs to
$[4,n-2]$ and appears in at least one core book, again giving a
conflict. Such an integer exists because the two external vertices
are nonconsecutive, and the chosen page shares only the root with
the regular triangle.

For two exceptions with labels $\ell<r$, the span bound gives
$r-\ell=1$. Write $\ell=k$, $r=k+1$.
The two exceptions leave at most $N-1$ candidate core pages, namely those in
\eqref{eq:equality-defective-core}. Since the actual core has $N-1$ pages,
all of them are present.
The same strict-interval test gives the root restrictions: if
$y>k+1$ at root $v_0$, use $q=\max\{k+1,x+1\}$; if $x<k$ at
root $v_2$, use $q=\min\{k,y-1\}$. The
union of the two core intervals still covers every possible
interior label in $[4,n-2]$, excluding root $v_1$.
\end{proof}

\section[Classification when there are m descending runs]{Classification when there are $m$ descending runs}
\label{sec:equality-classification}

Lemma~\ref{lem:eq-external-capacity} and
$s_B=2\gamma_B-d_{\F}(L)-d_{\F}(R)=(\gamma_B-d_{\F}(L))+(\gamma_B-d_{\F}(R))$ show that $s_B=0$ makes both
endpoints
saturated. If $\gamma_B>0$ and $s_B\leq1$, at least one is
positive and saturated; otherwise both degrees are at most
$\gamma_B-1$, giving $s_B\geq2$.

Call an endpoint \emph{pure} if it belongs to no exception or
$P$-free triangle. In a complete core split, a block not containing
$v_t$ that is used by a root-$v_0$ triangle lies wholly to the
left of $t$ and admits no root-$v_2$ incidence, by
Lemma~\ref{lem:eq-core-rigidity}. The block consists of two consecutive labels: it contains no $v_t$, and
since one of the labels is less than $t$, the other label is also less than $t$. The reflected statement holds
on the right. Also, if $t\geq n-2$, root-$v_2$ triangles are impossible:
their external vertices would be a consecutive pair in
$\{n-2,n-1\}$. Thus $v_{n-1}$ then belongs only to $P$-free
triangles: adjacency excludes root $v_0$, root $v_1$ is impossible,
and exception labels never equal $n-1$. Therefore
$d_{\F}(v_{n-1})\leq b$.

\subsection{Models I and II: at most one exception}

Here $b=\gamma_*=0$, $a\in\{0,1\}$, and total slack is $a$.
Suppose a regular triangle rooted at $v_0$ exists. Its external
vertices lie in distinct matching blocks; choose one not containing
$v_t$. That block is pure, lies to the left of $t$, and has
positive $\gamma_B$ and slack at most one. A positive saturated
endpoint therefore has only root-$v_0$ incidences. Lemma~\ref{lem:eq-root-zero} forces partner $v_{n-2}$, hence $t\geq n-2$. If $a=1$,
the exception is $E_t$, so $t=n-2$ and
$d_{\F}(v_{n-2})\geq2$; for $a=0$ this degree is at least one.
In both cases $d_{\F}(v_{n-2})\geq1+a$ and
$d_{\F}(v_{n-1})=0$. With $\gamma=\gamma_{e_{n-2}}$,
\[
 s_{e_{n-2}}=2\gamma-d_{\F}(v_{n-2})
 \geq\gamma\geq1+a>a,
\]
contradicting total slack $a$. Reflection excludes root $v_2$:
it exchanges the two core books and takes threshold $t$ to
$n+2-t$, preserving exceptions, external books, and total slack.
Thus $\F$ is empty in Model I and is $\{E_t\}$ in Model II.
The exception forbids exactly the remote-$v_1$ page in its external
book, because $v_0v_2$ has only $v_1$ on its short open arc; it
forbids no other external page. In any other external book, a
common vertex must be remote for the page, whose opposite side
is then a polygon boundary edge and cannot cross properly.
Exact completion yields forms A
and B, respectively.

\subsection[Model III: one exception and one P-free triangle]{Model III: one exception and one $P$-free triangle}

Write the exception as $E_t$ and the $P$-free triangle as $Q$.
Its vertices lie in three different matching blocks. Choose one
not containing $v_t$; at least two choices are available. Its
$Q$-endpoint has positive degree, so
zero slack makes both endpoints positive and saturated. Its mate
is pure, since it lies in neither $Q$ nor the exception; all its
incidences are therefore regular. If the block lies left
of $t$, all incidences at its pure mate have root $v_0$. Lemma~\ref{lem:eq-root-zero} forces partner $v_{n-2}$
and Lemma~\ref{lem:eq-core-rigidity} gives $t\geq n-2$, hence $t=n-2$. The exception and this regular triangle
give $d_{\F}(v_{n-2})\geq2$, whereas $d_{\F}(v_{n-1})\leq b=1$. This contradicts zero slack on
$e_{n-2}$, which requires $d_{\F}(v_{n-2})=d_{\F}(v_{n-1})=\gamma_{e_{n-2}}$. A block right of $t$ gives the
reflected contradiction on $e_3$. Model III is impossible.

\subsection{Model IV: two exceptions and core defect one}

Here the exceptions are $E_k,E_{k+1}$, $4\leq k\leq n-3$,
and every block has zero slack. If $k$ is even, they occupy
different blocks $B_1=\{v_{k-1},v_k\}$ and $B_2=\{v_{k+1},v_{k+2}\}$.
The endpoint $v_{k-1}$ is pure and admits only root-$v_0$
incidences, since root-$v_2$ labels are at least $k$. The exception $E_k$ forbids the remote-$v_1$ page of the $B_1$-book, so $\gamma_{B_1}\ge1$.
Zero slack makes $v_{k-1}$ positive and saturated. The forced
partner $v_{n-2}$ gives $n-2\leq k+1$, hence $k=n-3$.
But the resulting triangle $\{v_0,v_{k-1},v_{k+1}\}$ conflicts
with $E_k$ in the order $2<k-1<k<k+1$. Thus $k$ is odd, and
both exceptions occupy $B^*=e_k$.

Suppose a regular triangle rooted at $v_0$ exists. Its two external vertices lie in distinct matching blocks,
so one lies in a block $B$ other than $B^*$. By Lemma~\ref{lem:eq-core-rigidity}, this vertex has label at
most $k+1$. Since $B$ consists of two consecutive vertices and is disjoint from $B^*=e_k$, both labels in $B$
are less than $k$. The chosen vertex has positive type-$0$ degree because it lies in the assumed triangle. It
is saturated by zero slack and pure because both exceptions have their external vertices in $B^*$ and $b=0$.
Lemma~\ref{lem:eq-core-rigidity} excludes root-$v_2$ incidences at this vertex, so
Lemma~\ref{lem:eq-root-zero} forces the partner $v_{n-2}$. Thus $n-2\le k+1$, giving $k=n-3$, contrary to the
oddness of $k$. Similarly, a root-$v_2$ triangle would use a block with both labels greater than $k+1$. Its
pure positive saturated endpoint would have partner $v_4$ by Lemma~\ref{lem:eq-root-two}, giving $k\le4$,
again a contradiction. Consequently
\[
 \F=\{E_k,E_{k+1}\},\qquad 5\le k\le n-4,\qquad k\text{ odd}.
\]
The exceptions forbid the same remote-$v_1$ page in $B^*$. Lemma~\ref{lem:eq-core-rigidity} gives the core split in~\eqref{eq:equality-defective-core}. Exact completion gives form~C.

\begin{proposition}\label{prop:eq-max-runs}
Every extremal family with $m$ descending runs is a dihedral image
of form A, B, or C, and $z=d\in\{0,1,2\}$.
\end{proposition}
\begin{proof}
The non-descending double run gives form A. For a descending double
run, Models I, II, and IV give forms A, B, and C; Model III is
impossible.
\end{proof}

\section{Excluding the remaining equality case}
\label{sec:remaining}

It remains to exclude
\begin{equation}
 d=z=N,\qquad r=m-1,\qquad p=(m-1)N.
 \label{eq:rem-assumptions}
\end{equation}
For $n=5$, the boundary cycle has no three pairwise nonconsecutive
vertices, so $z=0$, contrary to $z=N=1$.  Assume henceforth $n\geq7$.
We first determine which vertices can support $\F$, and then use
the filled books to restrict their possible combinations.

\subsection{Support forced by equality}

The height bound is an equality throughout:
\begin{equation}
 p\leq\sum_{i=0}^{n-1}(h_i-h_{i+1})_+\leq rN=p.
 \label{eq:rem-height-equality}
\end{equation}
Each descending run drops by at most $N$. Since the total drop over all $r$ descending runs is $rN$
by~\eqref{eq:rem-height-equality}, each run drops from $N$ to $0$. Equality in the first inequality
of~\eqref{eq:rem-height-equality} forces every descending book to fill its height interval. Every other book has
no non-ear pages by~\eqref{eq:cuts}. Also, $2p+3z=nN$, so equality holds in~\eqref{eq:local} at every vertex.

\begin{equation}
 u_{i-1}+u_i+z_i=N\qquad(0\leq i<n).
 \label{eq:rem-local-equality}
\end{equation}
If the descending run lengths are $\ell_j$ and the non-descending run lengths are $q_j$, put
$\delta_D=\sum_{j=1}^r(\ell_j-1)$ and $\delta_U=\sum_{j=1}^r(q_j-1)$. The $2r=2m-2$ nonempty runs cover $n$
steps, so
\begin{equation}
 \delta_D+\delta_U=n-2r=3.
 \label{eq:rem-excess}
\end{equation}

\begin{lemma}
\label{lem:rem-support}
The endpoints of a one-step descending run have type-$0$ degree zero.
Every internal vertex of a non-descending run belongs to every triangle
of $\F$.  For a descending run $R$ of length $\ell\geq2$,
\[
 \sum_{v_i\in V(R)}z_i=(\ell-1)N,
\]
where $V(R)$ consists of the $\ell+1$ incident vertices of the boundary path for $R$.
\end{lemma}

\begin{proof}
A one-step descending book has $N$ pages and empty neighbors, so
\eqref{eq:rem-local-equality} gives degree zero at both endpoints.
An internal vertex of a non-descending run has two empty incident books,
hence degree $N=z$ and belongs to every triangle in $\F$.
Finally, sum \eqref{eq:rem-local-equality} over $V(R)$.
The books in $R$ contain $N$ pages in total, each counted twice, while
the two exterior books are empty.  The degree sum is therefore
$(\ell+1)N-2N=(\ell-1)N$.
\end{proof}

Let $U$ be the internal vertices of the non-descending runs, and put
$\eta=|U|=\delta_U$.  Let $R_1,\ldots,R_s$ be the descending runs
of length at least two, with excesses $\varepsilon_j=|R_j|-1$.  Then
\begin{equation}
 \eta+\sum_{j=1}^s\varepsilon_j=3.
 \label{eq:rem-budget}
\end{equation}
Every triangle in $\F$ contains $U$; its other vertices lie in the pairwise
disjoint sets $V(R_j)$.  Indeed, all remaining vertices are endpoints
of one-step descending runs and have degree zero.  Distinct descending
runs have disjoint incident vertex sets because at least one
non-descending step separates them.  For
$x_j(T)=|T\cap V(R_j)|$, Lemma~\ref{lem:rem-support} gives
\begin{equation}
 \sum_{j=1}^s x_j(T)=3-\eta,\qquad
 \sum_{T\in\F}x_j(T)=\sum_{v\in{V(R_j)}}d_\F(v)=\varepsilon_jN=\varepsilon_jz.
 \label{eq:rem-occupancy}
\end{equation}
Thus the average occupancy of $V(R_j)$ is $\varepsilon_j$.
In particular, if every triangle uses at most $\varepsilon_j$ vertices
there, equality forces every triangle to use exactly that many.

\subsection{Endpoint choices in a double descending run}

For a descending run of length two, rotate its vertices to $v_0$, $v_1$, $v_2$. The two steps are strictly
descending, so $N=h_0>h_1>h_2=0$. Put $t=3+h_1$. The complete height intervals therefore give
\begin{equation}
 U_0=[t,n-2],\qquad U_1=[4,t],\qquad4\leq t\leq n-2.
 \label{eq:rem-double-run}
\end{equation}
Since $u_0+u_1=N$, its middle vertex $v_1$ has type-$0$ degree zero.

\Needspace{9\baselineskip}
\begin{lemma}
\label{lem:rem-endpoints}
For a descending run of length two:
\begin{enumerate}
\item At most one triangle of $\F$ contains both endpoints.
\item Let $A$ and $B$ be nonempty vertex sets on the open boundary arc from $v_2$ to $v_0$ through
$v_3,\ldots,v_{n-1}$, with every vertex of $A$ preceding every vertex of $B$ along this arc. Among the
triangles in $\F$ containing exactly one endpoint of the run, one vertex of $A$, and one vertex of $B$, all
contain the same endpoint of the run.
\end{enumerate}
\end{lemma}

\begin{proof}
Use \eqref{eq:rem-double-run}.  A triangle containing both endpoints
is $\{v_0,v_2,v_q\}$, where $4\leq q\leq n-2$ because it is
type-$0$.  Compatibility with the filled $e_0$-book
requires $q\leq t$ and with the filled $e_1$-book requires $q\geq t$. Thus $q=t$, proving (1).

For (2), a choice rooted at $v_0$ with external labels $a < b$ requires $b \le t$, by the strict-interval
argument in Lemma~\ref{lem:eq-core-rigidity}. A choice rooted at $v_2$ with labels $a' < b'$ requires $a' \ge
t$. Since $a' \in A$ and $b \in B$, the ordered blocks give $a' < b$. Both endpoint choices would therefore
imply $b \le t \le a' < b$, a contradiction.
\end{proof}

\subsection[The case n at least 9]{The case $n\geq9$}

We prove $z\leq4$, contradicting $z=N\geq5$.  The possibilities
in \eqref{eq:rem-budget} are as follows.

\paragraph{Cases $\eta=3$ and $\eta=2$.}
If $\eta=3$, every triangle equals $U$, so $z\leq1$.
If $\eta=2$, there is one descending double run; every triangle
consists of $U$ and one of its endpoints, so $z\leq2$.

\paragraph{Case $\eta=1$.}
Write $U=\{w\}$.  The descending excesses sum to two.
If there is one run of length three, its four consecutive vertices
$A,B,C,D$ supply the other two vertices of each triangle.  Their
only nonconsecutive pairs are $AC,AD,BD$, giving $z\leq3$.

Otherwise there are two double runs $R_1,R_2$ with endpoint sets $B_1,B_2$, respectively. By
Lemma~\ref{lem:rem-endpoints}(1), at most one triangle contains both endpoints of each block, so at most two
such triangles occur in total. Every remaining triangle uses $w$ and one endpoint from each block. For each
$i\in\{1,2\}$, apply Lemma~\ref{lem:rem-endpoints}(2) to $R_i$, taking $A$ and $B$ to be $\{w\}$ and $B_{3-i}$
in the order in which they occur along the open boundary arc from $v_2$ to $v_0$ in the local labeling of
$R_i$. The vertices of the other run form a consecutive boundary segment, and $w$ lies outside that segment,
so all vertices of $A$ precede all vertices of $B$. The lemma fixes the endpoint chosen from each $B_i$,
leaving at most one such triangle. Hence $z\le2+1=3$.

\paragraph{Case $\eta=0$.}
The descending excesses sum to three. If there is one run of length four, every triangle is an independent
three-set in its five-vertex path.  Only positions $1,3,5$ work, so $z\leq1$.

If the long runs have lengths three and two, each triangle uses at
most two vertices of the first run.  Their average occupancy is two
by~\eqref{eq:rem-occupancy}, so every triangle uses exactly two vertices of the first run and one endpoint of the double run.  The possible pairs are
$AC,AD,BD$ in the four-vertex path $A,B,C,D$.
For a fixed pair $x<y$, the endpoint restrictions proved above require
$y\leq t$ for $v_0$ and $x\geq t$ for $v_2$.
Both would imply $y\le t\le x<y$, so each pair supports at most one triangle, giving $z\le3$.

Finally, suppose there are three double runs $R_1,R_2,R_3$ with endpoint sets $B_1,B_2,B_3$, respectively.
Lemma~\ref{lem:rem-endpoints}(1) permits at most one triangle containing both endpoints of each block, hence
at most three in total. Every remaining triangle chooses one endpoint per block. For each $i\in\{1,2,3\}$,
apply Lemma~\ref{lem:rem-endpoints}(2) to $R_i$, taking $A$ and $B$ to be the endpoint sets of the other two
runs in the order in which they occur along the open boundary arc from $v_2$ to $v_0$ in the local labeling of
$R_i$. These two runs occupy disjoint consecutive boundary segments, so all vertices of $A$ precede all
vertices of $B$. The lemma fixes the endpoint chosen from $B_i$, leaving at most one remaining triangle. Thus
$z\le4$, as required.

\subsection[The remaining order n=7]{The remaining order $n=7$}

Here $N=3$ and $r=2$, so the uniform bound $z\leq4$ is insufficient.
The cases $\eta=3,2$ already give $z<3$.
Suppose $\eta=1$, and write $U=\{w\}$.
If the descending lengths are three and one, let $A,B,C,D$ be the
vertices of the longer run.  The one-step run has degree-zero
endpoints, so only $wAC,wAD,wBD$ are possible.
The non-descending lengths are two and one; their double run has
internal vertex $w$ and joins an endpoint of each descending run.
Thus $w$ is adjacent to $A$ or $D$.  The first adjacency excludes
$wAC,wAD$, and the second excludes $wAD,wBD$, giving $z\leq1$.

If both descending runs have length two, rotate so that $w=v_1$.
Their vertex sets are $\{v_2,v_3,v_4\}$ and
$\{v_5,v_6,v_0\}$; the middle vertices $v_3,v_6$ have degree zero.
The vertices $v_0,v_2$ are adjacent to $w$ and cannot occur with it
in a type-$0$ triangle.  Only $\{v_1,v_4,v_5\}$ remains, but it
contains the boundary edge $v_4v_5$.  Hence $z=0$.

For $\eta=0$, the two descending lengths are four and one, or three
and two.  The first pattern gives $z\leq1$ by the five-vertex path
argument.  In the second, rotate to the step pattern $D^3GD^2G$,
where $D$ and $G$ denote descending and non-descending steps.
The first run has vertices $v_0,v_1,v_2,v_3$; the double run has
endpoints $v_4,v_6$ and middle vertex $v_5$ of degree zero.
By \eqref{eq:rem-occupancy}, every triangle uses two vertices of
the first run and one of $v_4,v_6$.
The possible pairs are $\{v_0,v_2\},\{v_0,v_3\},\{v_1,v_3\}$.
For endpoint $v_4$, the boundary edge $v_3v_4$ excludes the latter
two pairs; for $v_6$, the boundary edge $v_6v_0$ excludes the first
two.  Only
\[
 \{v_0,v_2,v_4\},\qquad\{v_1,v_3,v_6\}
\]
remain, giving $z\leq2<3$.  This excludes
\eqref{eq:rem-assumptions} for every odd $n\geq5$.

\section{Verification of the constructions}\label{sec:constructions}
\begin{proposition}\label{prop:constructions}
Every family in Definition~\ref{def:forms} is $S_3$-free and has $n+mN$ triangles.
\end{proposition}
\begin{proof}
By Lemma~\ref{lem:ears}, a pair of non-ear pages can conflict only if one belongs to the $e_0$-book
and the other to the $e_1$-book. For $x\in U_0$ and $y\in U_1$,
Lemma~\ref{lem:adjacent} with $i=1$ shows that $T_0(x)$ and $T_1(y)$ conflict exactly when $x<y$. The selected
labels satisfy $x\ge t\ge y$ in forms~A and~B, and $x\ge k+1>k\ge y$ in form~C. Thus all selected pages and
ears are compatible.

By the crossing test in the proof of Lemma~\ref{lem:exceptions}, an exception $E_k$ forbids core labels
$[3,k-1]$ in the $e_0$-book and $[k+1,n-1]$ in the $e_1$-book. It also forbids exactly the remote-$v_1$ page
in the external book containing $v_k$: at $v_k$, its opposite chord $v_0v_2$ has only $v_1$ in its short open
arc, so the opposite side of such a page crosses it precisely when its remote vertex is $v_1$. Remote vertices
$v_0,v_2$ give two shared vertices instead. In any other external book, a common vertex is the page's remote
vertex, whose opposite side is a boundary edge.

Form~B avoids both forbidden core intervals by taking $t=k$ and deletes the stated external page. In form~C
the consecutive exceptions $E_k,E_{k+1}$ impose exactly the prescribed core intervals. Since $k$ is odd, both exceptions forbid the same remote-$v_1$ page in the $e_k$-book. They share two vertices and cannot
conflict with each other. Thus all three forms are $S_3$-free.

There are $m-1$ external books. In form~A the core contains
\[
 |[t,n-2]|+|[4,t]|=(n-1-t)+(t-3)=N
\]
pages, including the endpoint thresholds, so $(p,z)=(mN,0)$. Form~B trades one page for one exception, giving
$(mN-1,1)$. Form~C loses one core and one external page and adds two exceptions, giving $(mN-2,2)$. Each form
has $n+p+z=n+mN$ triangles.
\end{proof}

\begin{proof}[Proof of Theorems~\ref{thm:value} and~\ref{thm:classification}]
Equation~\eqref{eq:upper} and Proposition~\ref{prop:constructions} prove Theorem~\ref{thm:value}. For
equality, $z=d\le N$ by~\eqref{eq:defect-bound}. The run bound leaves $r=m$, classified by
Proposition~\ref{prop:eq-max-runs}, or $r=m-1$ with $d=N$, excluded in Section~\ref{sec:remaining}.
Proposition~\ref{prop:constructions} gives the converse, and the dihedrally invariant type-$0$ counts $0,1,2$
distinguish the forms.
\end{proof}

\section*{Acknowledgments}
This research was supported by the National Key R\&D Program of China (Grant No.~2023YFA1010202), the
National Natural Science Foundation of China (Grant No.~12401448), and the Natural Science Foundation of
Fujian Province (Grant No.~2024J08030).

\section*{Declaration on the use of generative AI}
The author used ChatGPT to assist in discussing proof strategies, checking proofs, and improving the
exposition. The author takes full responsibility for the mathematical arguments, results, and conclusions, all
of which were carefully reviewed and verified by her.


\begin{thebibliography}{99}

\bibitem{AronovEtAl2019}
B.~Aronov, V.~Dujmovi\'c, P.~Morin, A.~Ooms, and L.~F.~S.~Xavier da Silveira,
More Tur\'an-type theorems for triangles in convex point sets,
\emph{Electron. J. Combin.} \textbf{26} (2019), no.~1, Paper~P1.8.
\href{https://doi.org/10.37236/7224}{doi:10.37236/7224}.

\bibitem{Brass2004}
P.~Bra\ss,
Tur\'an-type extremal problems for convex geometric hypergraphs,
in \emph{Towards a Theory of Geometric Graphs} (J.~Pach, ed.),
Contemp. Math., vol.~342, American Mathematical Society, Providence, RI, 2004, pp.~25--33.
\href{https://doi.org/10.1090/conm/342/06128}{doi:10.1090/conm/342/06128}.

\bibitem{BrassRoteSwanepoel2001}
P.~Bra\ss, G.~Rote, and K.~J.~Swanepoel,
Triangles of extremal area or perimeter in a finite planar point set,
\emph{Discrete Comput. Geom.} \textbf{26} (2001), no.~1, 51--58.
\href{https://doi.org/10.1007/s00454-001-0010-6}{doi:10.1007/s00454-001-0010-6}.

\bibitem{CapoyleasPach1992}
V.~Capoyleas and J.~Pach,
A Tur\'an-type theorem on chords of a convex polygon,
\emph{J. Combin. Theory Ser. B} \textbf{56} (1992), no.~1, 9--15.
\href{https://doi.org/10.1016/0095-8956(92)90003-G}{doi:10.1016/0095-8956(92)90003-G}.

\bibitem{Diestel2017}
R.~Diestel, \emph{Graph Theory}, 5th ed., Graduate Texts in Mathematics, vol.~173,
Springer, Berlin, Heidelberg, 2017.
\href{https://doi.org/10.1007/978-3-662-53622-3}{doi:10.1007/978-3-662-53622-3}.

\bibitem{FJKMV2021}
Z.~F\"uredi, T.~Jiang, A.~Kostochka, D.~Mubayi, and J.~Verstra\"ete,
Extremal problems for convex geometric hypergraphs and ordered hypergraphs,
\emph{Canad. J. Math.} \textbf{73} (2021), no.~6, 1648--1666.
\href{https://doi.org/10.4153/S0008414X20000632}{doi:10.4153/S0008414X20000632}.

\bibitem{FMOV2022}
Z.~F\"uredi, D.~Mubayi, J.~O'Neill, and J.~Verstra\"ete,
Extremal problems for pairs of triangles,
\emph{J. Combin. Theory Ser. B} \textbf{155} (2022), 83--110.
\href{https://doi.org/10.1016/j.jctb.2022.02.003}{doi:10.1016/j.jctb.2022.02.003}.

\bibitem{ONeillSpiro2023}
J.~O'Neill and S.~Spiro,
Saturation problems in convex geometric hypergraphs,
\emph{European J. Combin.} \textbf{110} (2023), Article~103702.
\href{https://doi.org/10.1016/j.ejc.2023.103702}{doi:10.1016/j.ejc.2023.103702}.

\end{thebibliography}
\end{document}